\documentclass[a4paper, 11pt]{article}

\usepackage[english]{babel}
\usepackage[T1]{fontenc}
\usepackage{amssymb}
\usepackage{amsthm}
\usepackage{mathtools}
\usepackage{tikz}
\usepackage[hidelinks]{hyperref}

\numberwithin{equation}{section}

\theoremstyle{plain}
\newtheorem{theorem}{Theorem}[section]

\newtheorem{corollary}[theorem]{Corollary}

\theoremstyle{definition}
\newtheorem{example}[theorem]{Example}
\newtheorem{remark}[theorem]{Remark}

\DeclarePairedDelimiter{\oo}{]}{[} 

\newcommand{\ee}{{\operatorname{e}}}
\newcommand{\ii}{{\operatorname{i}}}
\newcommand{\C}{\ensuremath{\mathbb{C}}}
\newcommand{\conj}[1]{\overline{#1}}
\DeclarePairedDelimiter{\abs}{\lvert}{\rvert}

\title{\textbf{An Enestr\"om--Kakeya theorem for polyanalytic polynomials}}
\author{Jan Zur\footnotemark[1]}
\date{December 2, 2026}

\begin{document}
\maketitle

\begin{abstract}
We extend the Enestr\"om--Kakeya theorem to polyanalytic polynomials with nonnegative coefficients. 
Under explicit coefficient conditions, the resulting bounds give a fixed annulus containing all zeros away from the origin.
We also extend the classical characterization of boundary zeros.
For harmonic polynomials with positive coefficients, we obtain zero-free annuli.
All findings are illustrated with examples.
\end{abstract}

\footnotetext[1]{Technische Universität Berlin, Institute of Mathematics, MA 3-3, Stra{\ss}e des 17. Juni 136, 10623 Berlin, Germany, \texttt{zur@math.tu-berlin.de}, ORCID: 0000-0002-5611-8900}


\paragraph*{Mathematics Subject Classification\,(2020):}
30C15, 30G30, 31A05.


\section{Introduction}\label{sect:intro}
A \emph{polyanalytic polynomial} is a complex-valued function of the form
\begin{equation} \label{eqn:polyanalytic_form}
P(z) = \sum_{k=0}^n p_k(z)\conj{z}^{k},
\end{equation}
where $p_0,\ldots,p_n$ are analytic polynomials; see~\cite{Balk1991}.
Often, the notation $P(z,\conj{z})$ is used instead of $P(z)$ because it emphasizes the polynomial structure in $z$ and $\conj{z}$. 
We write $P(z)$ throughout the paper.
Recent work has addressed the existence, number, and location of zeros of polyanalytic polynomials; see, e.g.,~\cite{LundbergRosenZhang2026,SeteZur2024}. 
Zero inclusion regions have also been obtained for certain families of harmonic polynomials, a special class of polyanalytic polynomials; see, e.g., \cite{Melman2025,Melman2026}. 
For example, the Lagrange bound and the classical Cauchy bounds on the zeros of analytic polynomials (see, e.g.,~\cite[Thms.~27.1 \&~27.2]{Marden1966}) have been extended to polyanalytic polynomials in~\cite[Thm.~3.1]{SeteZur2024}. 

We complement these results with a version of the Enestr\"om--Kakeya theorem for polyanalytic polynomials with nonnegative coefficients.
Under explicit coefficient conditions, it gives a fixed annulus containing all zeros away from the origin.
Recall the classical Enestr\"om--Kakeya theorem for analytic polynomials in its annular formulation.
\begin{theorem}[Enestr\"om--Kakeya] \label{thm:classical}
Let $p(z)=\sum_{k=0}^d a_k z^k$ be a polynomial of degree $d\geq1$ with
$a_k>0$ for $k=0,\ldots,d$. Then every zero $z$ of $p$ satisfies
\begin{equation} \label{eqn:classical_bound}
\min_{0\leq k<d}\frac{a_k}{a_{k+1}}
\leq \abs{z} \leq
\max_{0\leq k<d}\frac{a_k}{a_{k+1}}.
\end{equation}
\end{theorem}

Eneström~\cite{Enestrom1920} obtained an early form of the result in 1893 in a paper on pension funds and reproduced his argument in 1920. 
Kakeya~\cite{Kakeya1912} gave bounds in terms of ratios of consecutive coefficients in 1912. 
The modern closed-annulus formulation appears in~\cite[Thm.~B]{AndersonSaffVarga1979}.
Several generalizations relax the assumptions on the coefficients; see, e.g., \cite{JoyalLabelleRahman1967,GovilRahman1968, Melman2020} or the survey~\cite{GardnerGovil2014}.

Moreover, the zeros on the boundary of this annulus were characterized in~\cite[Thm.~1]{AndersonSaffVarga1979}.
\begin{theorem}\label{thm:classical_boundary}
Let $p$ be as in Theorem~\ref{thm:classical}, and denote the lower and upper
bounds in~\eqref{eqn:classical_bound} by $\alpha$ and $\beta$, respectively.
Set
\begin{align*}
g(\alpha)&=\gcd\bigl(\{d+1\}\cup
\{\,k:1\leq k\leq d,\ a_{k-1}>\alpha a_k\,\}\bigr),\\
g(\beta)&=\gcd\bigl(\{d+1\}\cup
\{\,k:1\leq k\leq d,\ a_{k-1}<\beta a_k\,\}\bigr).
\end{align*}
For $r\in\{\alpha,\beta\}$, the zeros of $p$ with $\abs{z}=r$ are
\begin{equation*}
z=r\ee^{\ii\varphi} \qquad \text{where} \qquad \varphi=\frac{2\pi j}{g(r)}, \quad j=1,\ldots,g(r)-1.
\end{equation*}
\end{theorem}

In Section~\ref{sect:results}, we extend Theorem~\ref{thm:classical} to polyanalytic polynomials and give conditions under which the resulting bounds yield a fixed inclusion annulus.
In Section~\ref{sect:consequences}, we give examples, discuss zero-free circles and extend Theorem~\ref{thm:classical_boundary} to polyanalytic polynomials.
In Section~\ref{sect:harmonic}, we specialize our results to harmonic polynomials.

\section{Main results}\label{sect:results}
Expanding the polynomials $p_k$ in \eqref{eqn:polyanalytic_form} gives the \emph{bivariate form} of a polyanalytic polynomial
\begin{equation} \label{eqn:polynomial}
P(z) = \sum_{h=0}^d \sum_{j+\ell=h} a_{j,\ell} z^j \conj{z}^{\ell},
\end{equation}
where $j,\ell \ge 0$. 
Using polar coordinates $z=r\ee^{\ii\varphi}$, we obtain the \emph{polar expansion} of $P$
\begin{equation} \label{eqn:polar_form}
P(r\ee^{\ii \varphi})= \sum_{h=0}^d \sum_{j+\ell=h} a_{j,\ell} r^h \ee^{\ii(j-\ell)\varphi}.
\end{equation}
For fixed $\varphi$ this is a polynomial in $r$, and for fixed $r > 0$ this is a trigonometric polynomial in $\varphi$.
In what follows, we always assume $a_{j, \ell} \ge 0$ in~\eqref{eqn:polynomial}. 
We call $j-\ell$ the \emph{angular exponent} of a term $a_{j,\ell}z^j\conj{z}^{\ell}$. 
For each integer $k$, collecting the terms with angular exponent $k$ gives the \emph{coefficient polynomial}
\begin{equation} \label{eqn:polar_coefficients}
b_k(r)=\sum_{j-\ell=k}a_{j,\ell}r^{j+\ell},
\end{equation}
where we set $a_{j,\ell}=0$ for $j+\ell>d$.
Grouping the terms in~\eqref{eqn:polar_form} by angular exponent gives
\begin{equation} \label{eqn:grouped_polar_form}
P(r\ee^{\ii \varphi})=\sum_{k=-d}^d b_k(r)\ee^{\ii k\varphi}.
\end{equation}
\begin{example}\label{exp:polar_coefficients}
We consider the polyanalytic polynomial
\begin{equation*}
P(z)=1+2\conj{z}+3z+z\conj{z}+z\conj{z}^{2}+4z^2\conj{z}.
\end{equation*}
The terms $2\conj{z}$ and $z\conj{z}^{2}$ both have angular exponent $-1$ and hence contribute to $b_{-1}(r)$. 
The polar expansion of $P$ is
\begin{align*}
P(r\ee^{\ii \varphi})&=(2r+r^3)\ee^{-\ii\varphi}+(1+r^2)+(3r+4r^3)\ee^{\ii\varphi}\\
&=b_{-1}(r)\ee^{-\ii\varphi}+b_0(r)+b_1(r)\ee^{\ii\varphi}.
\end{align*}
\end{example}

An integer $k$ is an \emph{angular exponent} of $P$ if $b_k$ is not identically zero. 
In the sequel, we assume that the angular exponents of $P$ are exactly the consecutive integers $m,m+1,\ldots,n$. 
Moreover, we call $N=n-m$ the \emph{angular span} of $P$. 
The polynomial $P$ in Example~\ref{exp:polar_coefficients} has the
consecutive angular exponents $-1,0,1$ and angular span $N=2$.

For $m=n$, the polar expansion reduces to
\begin{equation}
P(r\ee^{\ii\varphi})=b_m(r)\ee^{\ii m\varphi}.
\end{equation}
Since $b_m$ is a nonzero polynomial with nonnegative coefficients, we have
$b_m(r)>0$ for $r>0$. Thus $P$ has no nonzero zeros.

Now we can formulate our main results. First, we prove a bound on the modulus of a zero using the polar expansion of $P$ and the classical Eneström--Kakeya theorem.
\begin{theorem} \label{thm:location}
Let $P$ be a polyanalytic polynomial with nonnegative coefficients and
consecutive angular exponents $m,m+1,\ldots,n$, where $m<n$.
If $z$ is a zero of $P$ with $\abs z = r> 0$, then
\begin{equation} \label{eqn:ratio_bound}
\min_{m\leq k<n}\frac{rb_k(r)}{b_{k+1}(r)}
\leq r\leq
\max_{m\leq k<n}\frac{rb_k(r)}{b_{k+1}(r)}.
\end{equation}
\end{theorem}
\begin{proof}
Fix $r>0$ and define
\begin{equation} \label{eqn:auxiliary}
 Q_r(w)=\sum_{k=m}^n b_k(r)w^{k-m}.
\end{equation}
Then we have $Q_r(\ee^{\ii\varphi})=\ee^{-\ii m\varphi}P(r\ee^{\ii\varphi})$.
By \eqref{eqn:auxiliary}, $z=r\ee^{\ii\varphi}$ is a zero of $P$ if and only if $\ee^{\ii\varphi}$ is a zero of $Q_r$.
For $m\leq k\leq n$, each $b_k$ is a nonzero polynomial with nonnegative coefficients, so $b_k(r)>0$.  
If $P(r\ee^{\ii\varphi})=0$, Theorem~\ref{thm:classical}  applied to $Q_r$ at its zero $\ee^{\ii\varphi}$ yields
\begin{equation} \label{eqn:unit_circle_bound}
\min_{m\leq k<n}\frac{b_k(r)}{b_{k+1}(r)}
\leq 1\leq
\max_{m\leq k<n}\frac{b_k(r)}{b_{k+1}(r)}.
\end{equation}
Multiplying these bounds by $r$ gives~\eqref{eqn:ratio_bound}.
\end{proof}

For an analytic polynomial $p$ as in Theorem~\ref{thm:classical}, we have $m=0$, $n=d$, and $b_k(r)=a_k r^k$ for $0\leq k\leq d$.
Since $p(0)=a_0>0$, Theorem~\ref{thm:location} applies to every zero of $p$. 
Using $\frac{r b_k(r)}{b_{k+1}(r)}=\frac{a_k}{a_{k+1}}$ we obtain Theorem~\ref{thm:classical}.

Next, we prove the polyanalytic Eneström--Kakeya theorem.
\begin{theorem}\label{thm:annulus}
Let $P$ be a polyanalytic polynomial with nonnegative coefficients and consecutive angular exponents $m,m+1,\ldots,n$, where $m<n$.
Define
\begin{equation} \label{eqn:annulus_bounds}
\alpha=\min_{m\leq k<n}\inf_{r>0}\frac{r b_k(r)}{b_{k+1}(r)},
\qquad
\beta=\max_{m\leq k<n}\sup_{r>0}\frac{r b_k(r)}{b_{k+1}(r)}.
\end{equation}
The bounds satisfy $0<\alpha\leq\beta<\infty$ if and only if $r b_k(r)$ and $b_{k+1}(r)$ have the same lowest and highest powers for every $m\leq k<n$.
In this case, all zeros $z \neq 0$ of $P$ lie in the annulus
\begin{equation}
A_{\alpha,\beta}=\{z\in\C:\alpha\leq\abs{z}\leq\beta\}.
\end{equation}
\end{theorem}
\begin{proof}
For each $k = m, m+1, \dots n-1$, the function 
\begin{equation*}
f_k: \oo{0,\infty} \to \oo{0,\infty}, \quad r \mapsto  \frac{rb_k(r)}{b_{k+1}(r)},
\end{equation*} 
is positive and continuous. 
If the lowest powers of $rb_k(r)$ and $b_{k+1}(r)$ match, we have $\lim_{r \searrow 0} f_k(r) > 0$.
Similarly, if the highest powers match, we have $\lim_{r \to \infty} f_k(r)> 0$. 
If both powers match, the endpoint limits are finite and positive. 
Together with the continuity and positivity of $f_k$ on $\oo{0, \infty}$, these limits give a positive infimum and a finite supremum.
Since there are only finitely many $k$, this gives $0<\alpha\leq\beta<\infty$. 

Conversely, if the lowest or highest powers of $rb_k(r)$ and $b_{k+1}(r)$ differ for some $k$, then $f_k(r)$ tends to $0$ or $\infty$ at the corresponding endpoint ($r \searrow 0$ or $r \to \infty$). 
This mismatch leads to $\alpha = 0$ or $\beta = \infty$.

If $P$ has a zero $z$ with $\abs z = r > 0$, then we obtain
\begin{equation*}
\alpha \le\min_{m\leq k<n}\frac{rb_k(r)}{b_{k+1}(r)}
\leq r\leq
\max_{m\leq k<n}\frac{rb_k(r)}{b_{k+1}(r)} \le \beta
\end{equation*}
by Theorem~\ref{thm:location}, which proves the assertion.
\end{proof}

The following corollary gives a possibly coarser annulus bound by comparing the coefficients of the polynomials $r b_k(r)$ and $b_{k+1}(r)$ for $m\leq k<n$.

For polynomials $p(z) = \sum_{j = 0}^d \alpha_j z^j$ and $q(z) = \sum_{j = 0}^d \beta_j z^j$, we say $p \le q$ holds \emph{coefficientwise} if $\alpha_j \le \beta_j$ for all $j = 0, \dots, d$.
\begin{corollary} \label{cor:coefficientwise}
Let $P$ be a polyanalytic polynomial with nonnegative coefficients and consecutive angular exponents $m,m+1,\ldots,n$, where $m<n$.
Moreover, let $0<\alpha_0\leq\beta_0$ such that
\begin{equation}\label{eq:coeff_ineq}
\alpha_0 b_{k+1}\leq r b_k\leq\beta_0 b_{k+1},
\qquad k=m,\ldots,n-1,
\end{equation}
holds coefficientwise as polynomials in $r$. Then all zeros $z \neq 0$ of $P$ lie in the annulus
\begin{equation*}
A_{\alpha_0,\beta_0}=\{z\in\C:\alpha_0\leq\abs{z}\leq\beta_0\}.
\end{equation*}
\end{corollary}
\begin{proof}
Suppose $0 < \alpha_0 \le \beta_0$ and that the inequalities~\eqref{eq:coeff_ineq} hold coefficientwise.
Evaluating the coefficientwise inequalities at $r>0$ and dividing these by $b_{k+1}(r)>0$ yields
\begin{equation}\label{eq:tmp3}
\alpha_0\leq\frac{r b_k(r)}{b_{k+1}(r)}\leq\beta_0, \qquad k=m,\ldots,n-1,
\end{equation}
for all $r > 0$.
If $P$ has a zero $z$ with $\abs z = r>0$, we have
\begin{equation*}
\alpha_0 \le\min_{m\leq k<n}\frac{rb_k(r)}{b_{k+1}(r)}
\leq r\leq
\max_{m\leq k<n}\frac{rb_k(r)}{b_{k+1}(r)} \le \beta_0
\end{equation*}
by Theorem~\ref{thm:location}.
\end{proof}
Note that the coefficientwise radii $\alpha_0,\beta_0$ can be read off directly from the coefficients of $P$, while $\alpha,\beta$ are the best uniform bounds on the ratios $\frac{rb_k(r)}{b_{k+1}(r)}$ for $r>0$.
They satisfy $\alpha_0\leq\alpha\leq\beta\leq\beta_0$ by~\eqref{eq:tmp3}.

\section{Consequences for zero location}\label{sect:consequences}
\begin{figure}[t]
\centering
\includegraphics[width=\linewidth]{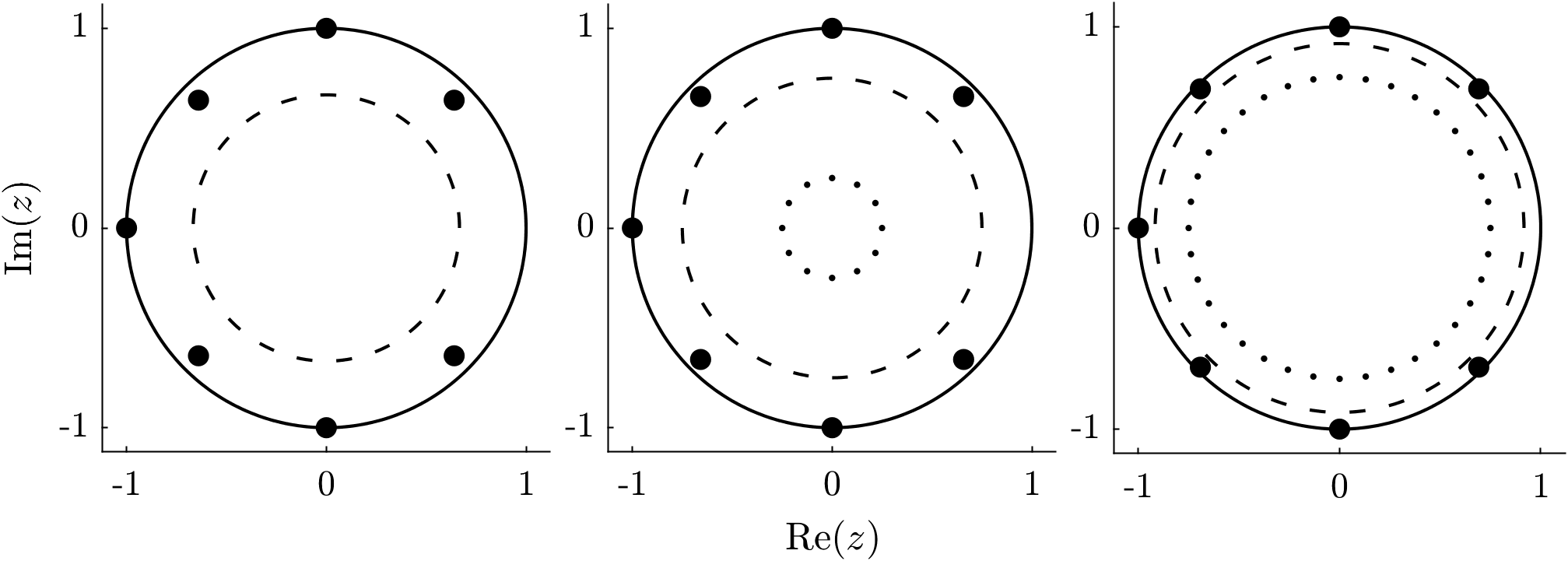}
\caption{Zeros and inclusion annuli in Example~\ref{ex:intermediate_powers} for $\varepsilon=0,\frac14,\frac34$ from left to right. 
The solid, dashed and dotted (for $\varepsilon > 0$) circles mark the common outer boundary, the inner boundary in Theorem~\ref{thm:annulus}, and the inner boundary in Corollary~\ref{cor:coefficientwise}, respectively. 
The zeros (black dots) were computed using the complex formulation of Newton’s method for real-differentiable complex-valued functions from~\cite{SeteZur2020}.
The maximum absolute residual was $2.577\cdot 10^{-15}$.}
\label{fig:example31}
\end{figure}

In this section, we illustrate and discuss the results of Section~\ref{sect:results}.
We start by comparing the inclusion annuli in Theorem~\ref{thm:annulus} and Corollary~\ref{cor:coefficientwise}. 
\begin{example} \label{ex:intermediate_powers}
Let $0\leq\varepsilon<1$ and consider the polyanalytic polynomial
\begin{equation*}
P_\varepsilon(z)=(1+z+z^2+z^3)\bigl(1+\varepsilon\abs{z}^2+\abs{z}^4+z^4(1+\abs{z}^2+\abs{z}^4)\bigr).
\end{equation*}
The nonzero coefficient polynomials of $P_\varepsilon$ are
\begin{equation*}
b_k(r)=
\begin{cases}
r^k(1+\varepsilon r^2+r^4), & 0\leq k\leq3,\\
r^k(1+r^2+r^4), & 4\leq k\leq7.
\end{cases}
\end{equation*}
Since $r b_k(r)=b_{k+1}(r)$ for $0\leq k<7$ with $k \neq 3$, only $r b_3(r)$ and $b_4(r)$ need to be compared.

First, we determine the inclusion annulus according to Corollary~\ref{cor:coefficientwise}. 
The polynomials $r b_3(r)$ and $b_4(r)$ have lowest common power $r^4$ and highest common power $r^8$. 
If $\varepsilon=0$, the term $r^6$ is absent in $r b_3(r)$ and has coefficient $1$ in $b_4(r)$. 
The best coefficientwise lower bound is therefore $0$.
For $0<\varepsilon<1$, the ratios of the coefficients of $r^4,r^6,r^8$ are $1,\varepsilon,1$, respectively. 
The best coefficientwise radii are therefore $\alpha_0=\varepsilon$ and $\beta_0 = 1$. 
We obtain
\begin{equation*}
A_{\alpha_0,\beta_0}=\{z\in\C:\varepsilon\leq\abs{z}\leq1\}.
\end{equation*}

Next, we determine the inclusion annulus according to Theorem~\ref{thm:annulus}.  
For $r>0$, we have 
\begin{equation*}
\frac{r b_3(r)}{b_4(r)}=1-(1-\varepsilon)\frac{r^2}{1+r^2+r^4}\geq \frac{2+\varepsilon}{3},
\end{equation*}
since $1+r^4\geq 2r^2$ with equality at $r=1$.
Thus, the minimum of the ratio is $\frac{2+\varepsilon}{3}$. 
Moreover, the ratio tends to $1$ as $r\searrow 0$ and as $r\to\infty$. 
This leads to the inclusion annulus
\begin{equation*}
A_{\alpha,\beta}=\left\{z\in\C:\frac{2+\varepsilon}{3}\leq\abs{z}\leq1\right\}
\end{equation*}
in Theorem~\ref{thm:annulus}. For $0<\varepsilon<1$, this annulus is strictly narrower than the annulus $A_{\alpha_0,\beta_0}$ in Corollary~\ref{cor:coefficientwise}; see Figure~\ref{fig:example31}.
\end{example}

The polyanalytic Lagrange and Cauchy bounds in~\cite[Thm.~3.1]{SeteZur2024} give zero inclusion disks. 
The next example compares their radii $r_0, r_1, r_2$ with the outer radius of the Eneström--Kakeya inclusion annulus in Theorem~\ref{thm:annulus}.

\begin{example}
Let $\lambda>0$ and let $N\geq3$ be odd. Consider the polyanalytic polynomial
\begin{equation*}
P_{\lambda}(z)=(\lambda+\abs{z}^2)\sum_{k=0}^{N-1}z^k+(\lambda+2\abs{z}^2)z^N.
\end{equation*}
For $0\leq k < N-1$, we have
\begin{equation*}
\frac{r b_k(r)}{b_{k+1}(r)} = 1 \qquad \text{and} \qquad \frac{r b_{N-1}(r)}{b_{N}(r)} = \frac{\lambda+r^2}{\lambda+2r^2} \le 1.
\end{equation*}
Theorem~\ref{thm:annulus} gives $\beta=1$. Applying Theorem~\ref{thm:location} for $0<r\leq1$ then yields $\frac{\lambda+1}{\lambda+2}\leq\abs{z}\leq1$ for every zero $z$ of $P_\lambda$.
For fixed $N$ the annulus shrinks to the unit circle as $\lambda \to \infty$.

For the radii in~\cite[Thm.~3.1]{SeteZur2024}, we have $r_1=\frac{(N+1)\lambda+N}{2}$ (Lagrange bound), $r_2=1+\frac{\lambda+1}{2}$ (Cauchy bound), and $r_0>\sqrt{\frac\lambda2}$ (Cauchy radius). 
See also Table~\ref{tab:bound_comparison}.
For fixed $N$, all three radii tend to infinity as $\lambda\to\infty$. 
\end{example}

\begin{table}[!htbp]
\centering
\begin{tabular}{rrcccc}
$N$ & $\lambda$ & $\beta$ in Theorem~\ref{thm:annulus} & $r_1$ &  $r_2$ &  $r_0$\\
\hline
3 & 1 & 1 & 3.5 & 2 & $\approx$ 1.651\\
3 & 10 & 1 & 21.5 & 6.5 & $\approx$ 3.086\\
3 & 100 & 1 & 201.5 & 51.5 & $\approx$ 7.859\\
5 & 1 & 1 & 5.5 & 2 & $\approx$ 1.745\\
5 & 10 & 1 & 32.5 & 6.5 & $\approx$ 3.106\\
5 & 100 & 1 & 302.5 & 51.5 & $\approx$ 7.861\\
\end{tabular}
\caption{Comparison of the radii in Theorem~\ref{thm:annulus} and~\cite[Thm.~3.1]{SeteZur2024}.}
\label{tab:bound_comparison}
\end{table}

Next, we use Theorem~\ref{thm:location} to identify zero-free circles by comparing consecutive $b_k$ at $r>0$. 
If the sequence $b_m(r), b_{m+1}(r), \dots, b_n(r)$ is monotone, we can determine the zeros on $\abs{z}=r$, in particular on the boundary circles of the inclusion annulus in Theorem~\ref{thm:annulus}.

\begin{remark}\label{rem:radius_test}
For $m\leq k<n$, define
\begin{equation*}
d_k(r)=b_{k+1}(r)-b_k(r).
\end{equation*}
For $r > 0$, the difference $d_k(r)$ has the same sign as $r-\frac{r b_k(r)}{b_{k+1}(r)}$ and~\eqref{eqn:ratio_bound} is therefore equivalent to
\begin{equation*}
\min_{m\leq k<n}d_k(r)\leq 0\leq\max_{m\leq k<n}d_k(r).
\end{equation*}
Thus, there is no zero $z$ with $\abs{z}=r$ if the $d_k(r)$ are positive or all are negative. 
Remove from $\oo{0,\infty}$ every radius $r$ that is a zero of at least one $d_k$. 
Every such removed radius satisfies the displayed inequalities. 
On each remaining open interval, each $d_k$ is either positive throughout or negative throughout.
Evaluating $d_m, d_{m+1}, \dots, d_{n-1}$ at one radius in each interval determines which remaining radii satisfy the necessary condition~\eqref{eqn:ratio_bound}.
\end{remark}

We illustrate Remark~\ref{rem:radius_test} in the next example.
\begin{example} \label{ex:radius_test}
\begin{enumerate}
\renewcommand{\labelenumi}{\textup{(\roman{enumi})}}
\item The polyanalytic polynomial 
\begin{equation*}
P(z)=1+2z+2\conj{z} = 1+4\operatorname{Re}(z)
\end{equation*}
vanishes on the line $\operatorname{Re}(z)=-\frac14$.
We have $b_{-1}(r)=b_1(r)=2r$ and $b_0(r)=1$. 
Thus $d_{-1}(r)=1-2r=-d_0(r)$, and the test in Remark~\ref{rem:radius_test} admits every positive radius.

\item Next, consider the polynomial
\begin{equation*}
P(z)=6 + 11z +6z\conj z+ z^2\conj z=6+6\abs{z}^2+(11+\abs{z}^2)z.
\end{equation*}
The nonzero coefficient polynomials are $b_0(r)=6+6r^2$ and $b_1(r)=r(11+r^2)$. 
Thus, the test in Remark~\ref{rem:radius_test} reduces to 
\begin{equation*}
0 = d_0(r)=r(11+r^2)-(6+6r^2)=(r-1)(r-2)(r-3).
\end{equation*}
At each of the radii $r=1,2,3$, we have 
\begin{equation*}
P(z)=(11+r^2)(z+r)
\end{equation*}
for $\abs z = r$.
In particular, $z=-r$ is the only zero on the respective circles. 
Since $P(0)=6$, the zeros of $P$ are exactly $-1,-2,-3$.
\end{enumerate}
\end{example}

\begin{figure}[t]
\centering
\begin{tikzpicture}[font=\small,
    data/.style={blue!65!black, semithick},
    point/.style={circle, fill=black, inner sep=1.6pt}]
  \begin{scope}[x=0.35cm, y=0.63cm]
    \foreach \level in {1,2,3} {
      \draw[gray!25] (-0.55,\level) -- (11.35,\level);
      \node[left] at (-0.55,\level) {$\level$};
    }
    \draw[->] (-0.55,0) -- (12.05,0) node[below right] {$k-m$};
    \draw[->] (-0.55,0) -- (-0.55,3.65) node[above] {$b_k(1)$};
    \foreach \index in {0,4,8,11} {
      \draw (\index,0) -- ++(0,-0.1) node[below] {$\index$};
    }
    \foreach \index in {0,...,11} {
      \pgfmathtruncatemacro{\level}{1+floor(\index/4)}
      \node[point] at (\index,\level) {};
    }
  \end{scope}
  \begin{scope}[shift={(7.05cm,1.11cm)}]
    \draw[->, black] (-1.47,0) -- (1.48,0)
      node[right] {$\operatorname{Re}(z)$};
    \draw[->, black] (0,-1.35) -- (0,1.40)
      node[above] {$\operatorname{Im}(z)$};
    \draw[semithick, black] (0,0) circle[radius=1.03];
    \node[point] at (0,1.03) {};
    \node[point] at (-1.03,0) {};
    \node[point] at (0,-1.03) {};
    \node[above right] at (0,1.03) {$\ii$};
    \node[above left] at (-1.03,0) {$-1$};
    \node[below right] at (0,-1.03) {$-\ii$};
  \end{scope}
\end{tikzpicture}
\caption{Illustration of Example~\ref{ex:fixed_circle}.
The $N+1=12$ coefficients $b_k(1)$ on the left increase at $k-m=4$ and $k-m=8$, giving $g(1)=\gcd(12,4,8)=4$.
On the right, the dots mark the zeros on $\abs{z}=1$.}
\label{fig:fixed_circle}
\end{figure}
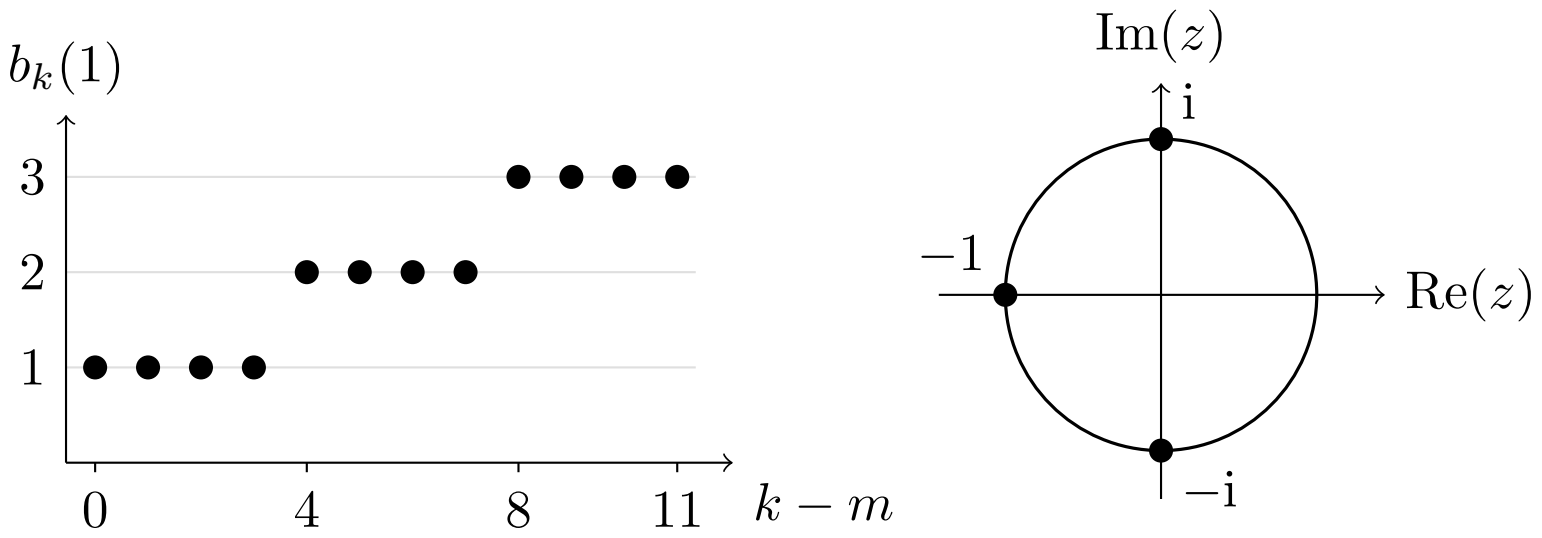

For a fixed radius $r>0$, the next theorem gives the arguments of the zeros
on $\abs{z}=r$ provided that the sequence $b_m(r), b_{m+1}(r), \ldots,b_n(r)$ is monotone.
Figure~\ref{fig:fixed_circle} illustrates the construction.

\begin{theorem}\label{thm:boundary}
Let $P$ be a polyanalytic polynomial with nonnegative coefficients, consecutive angular exponents $m, m+1, \dots, n$, and angular span $N = n-m$.
Moreover, let $r > 0$ such that the sequence $b_m(r),b_{m+1}(r),\dots,b_n(r)$ is monotone (not necessarily strict). 
Define
\begin{equation} \label{eqn:gcd}
g(r)=\gcd\bigl(\{N+1\}\cup
\{\,k-m : m<k\leq n,\ b_k(r)\ne b_{k-1}(r)\,\}\bigr).
\end{equation}
Then the zeros of $P$ with $\abs{z}=r$ are 
\begin{equation}
z=r\ee^{\ii\varphi} \qquad \text{with} \qquad \varphi=\frac{2\pi j}{g(r)}, \quad j=1,\ldots,g(r)-1.
\end{equation}
\end{theorem}
\begin{proof}
If $N=0$, then $g(r)=1$ and $P$ has no zeros on $\abs{z}=r$.

For $N\geq1$, recall the polar expansion from the proof of Theorem~\ref{thm:location}
\begin{equation*}
P(r\ee^{\ii\varphi})=\ee^{\ii m\varphi}Q_r(\ee^{\ii\varphi})\qquad \text{where} \qquad  Q_r(w)=\sum_{k=m}^n b_k(r)w^{k-m}.
\end{equation*}
The point $z = r\ee^{\ii\varphi}$ is a zero of $P$ if and only if $w = \ee^{\ii\varphi}$ is a zero of $Q_r$. 
We have
\begin{equation*}
(1-w)Q_r(w)=b_m(r)+\sum_{k=m+1}^{n}\bigl(b_k(r)-b_{k-1}(r)\bigr)w^{k-m}-b_n(r)w^{N+1}.
\end{equation*}
Using $Q_r(w)=0$, we obtain  
\begin{equation}\label{eq:tmp}
b_n(r)w^{N+1}-b_m(r)=\sum_{k=m+1}^{n}\bigl(b_k(r)-b_{k-1}(r)\bigr)w^{k-m}.
\end{equation}
With $\abs{w}=1$, we get
\begin{align*}
\abs{b_n(r)-b_m(r)}
&\leq \abs{b_n(r)w^{N+1}-b_m(r)} \\
&=\abs*{\sum_{k=m+1}^{n}\bigl(b_k(r)-b_{k-1}(r)\bigr)w^{k-m}} \\
&\leq \sum_{k=m+1}^{n}\abs{b_k(r)-b_{k-1}(r)}
=\abs{b_n(r)-b_m(r)}.
\end{align*}
Since $b_m(r),b_n(r)>0$, equality in the first line gives $w^{N+1}=1$. 
Using $w^{N+1}=1$ 
and taking real parts in~\eqref{eq:tmp} yields
\begin{equation*}
\sum_{k=m+1}^{n}\bigl(b_k(r)-b_{k-1}(r)\bigr)
\bigl(1-\operatorname{Re}(w^{k-m})\bigr)=0.
\end{equation*}
By monotonicity, the differences in the above sum are either all nonnegative or all nonpositive. 
Since $1-\operatorname{Re}(w^{k-m})\geq0$, each summand must vanish. 
Thus $w^{k-m}=1$ whenever $b_k(r)\ne b_{k-1}(r)$.
By Bézout's identity~\cite[Thm.~1.5]{NivenZuckermanMontgomery1991}, these conditions and $w^{N+1}=1$ together are equivalent to $w^{g(r)}=1$.
Since $Q_r(1)=\sum_{k=m}^n b_k(r)>0$, every zero of $Q_r$ on the unit circle is a $g(r)$-th root of unity other than $1$.

Conversely, let us assume $w^{g(r)}=1$ and $w\ne1$. 
Then $w^{k-m}=1$ whenever $b_k(r)\ne b_{k-1}(r)$ and $w^{N+1} = 1$ imply $(1-w)Q_r(w) = 0$. 
Since $w \ne 1$, we have $Q_r(w) = 0$.
\end{proof}

Suppose $0 < \alpha \le \beta < \infty$. For the inclusion annulus in Theorem~\ref{thm:annulus}, the bounds in~\eqref{eqn:annulus_bounds} give
\begin{equation*}
\frac{r}{\beta}\leq \frac{b_{k+1}(r)}{b_k(r)}\leq \frac{r}{\alpha}
\end{equation*} 
for all $r>0$ and $m\leq k<n$.
Thus $b_m(\alpha), b_{m+1}(\alpha), \dots b_{n}(\alpha)$ is nonincreasing and $b_m(\beta), b_{m+1}(\beta), \dots b_{n}(\beta)$ is nondecreasing. 
Theorem~\ref{thm:boundary} therefore determines the zeros on both boundary circles.
The same argument applies to the radii $\alpha_0,\beta_0$ in Corollary~\ref{cor:coefficientwise}.

\begin{example} \label{ex:fixed_circle}
Consider the polyanalytic polynomial
\begin{equation*}
P(z)=1+z\conj{z}+2\sum_{k=1}^{3}z^k+3\sum_{k=4}^{7}z^k + \sum_{k=1}^{4}\conj{z}^{k}.
\end{equation*}
For $r=1$, the coefficients $b_{-4}(1),\ldots,b_7(1)$ form three blocks of $4$ equal entries with values $1$, $2$, and $3$, as in Figure~\ref{fig:fixed_circle}. 
Here $g(1)=4$, so Theorem~\ref{thm:boundary} gives exactly the zeros $\ii,-1,-\ii$ on the unit circle.
\end{example}

\section{Harmonic polynomials}\label{sect:harmonic}

A harmonic polynomial has the form 
\begin{equation}
f(z)=p(z)+\conj{q(z)},
\end{equation} 
where $p$ and $q$ are analytic polynomials of respective degrees $n$ and $m$.
It was shown in~\cite{Wilmshurst1998} that $f$ has at most $n^2$ distinct zeros for  $n > m \ge 1$ and that this bound is sharp for $m=n-1$. 
Moreover, for $n\geq2$ and $m=n-1$, every integer from $n$ to $n^2$ occurs as the number of distinct zeros of a harmonic polynomial~\cite[Sect.~5]{SeteZur2021}.
In~\cite{Lundberg2023} it was proved by probabilistic arguments that for each pair of degrees $(n,m)$ $f$ can have at least $\lceil n\sqrt{m}\rceil$ distinct zeros.
For surveys of zero counting, see~\cite{BeneteauHudson2018,KhavinsonNeumann2008}.

The location of zeros is also an active research topic. For example, in~\cite{Melman2025,Melman2026} zero inclusion regions for certain families of harmonic polynomials are obtained.
Here, we give zero-free annuli for harmonic polynomials with positive coefficients.

\begin{corollary} \label{cor:harmonic}
Let a harmonic polynomial
\begin{equation*}
f(z)=\sum_{k=0}^{n}a_kz^k+\sum_{k=1}^{m}c_k\conj{z}^{k},
\qquad n,m\geq1,
\end{equation*}
with $a_k, c_k > 0$. 
Moreover, let $\alpha_a$ and $\beta_a$ be the minimum and maximum of $\frac{a_{k}}{a_{k+1}}$ for $0\leq k< n$, and let $\alpha_c$ and $\beta_c$ be the minimum
and maximum of $\frac{c_{k}}{c_{k+1}}$ for $0\leq k< m$, where we set $c_0 = a_0$. 
Any zero $z$ of $f$ with $\abs z = r > 0$ satisfies
\begin{equation}
\min\left\{\alpha_a,\frac{r^2}{\beta_c}\right\}
\leq r\leq
\max\left\{\beta_a,\frac{r^2}{\alpha_c}\right\}.
\end{equation}
Consequently, the annuli
\begin{equation}
\{z \in \C : \beta_a<\abs{z}<\alpha_c\}\qquad \text{and} \qquad \{z \in \C : \beta_c<\abs{z}<\alpha_a\}
\end{equation}
contain no zero of $f$. 
\end{corollary}
\begin{proof}
The harmonic polynomial $f$ is also a polyanalytic polynomial with nonnegative coefficients and consecutive angular exponents $-m,-m+1,\ldots,n$.

We have $b_k(r)=a_k r^k$ for $0\leq k\leq n$ and $b_{-k}(r)=c_k r^k$ for $1\leq k\leq m$. 
The ratios in~\eqref{eqn:ratio_bound} are
\begin{equation*}
\frac{rb_{k}(r)}{b_{k+1}(r)}=\frac{a_{k}}{a_{k+1}} \qquad \text{and} \qquad \frac{rb_{-k}(r)}{b_{-k+1}(r)}=r^2\,\frac{c_k}{c_{k-1}}.
\end{equation*}
Theorem~\ref{thm:location} therefore gives, for a zero $z$ with $\abs z = r > 0$
\begin{equation*}
\min\left\{\alpha_a,\frac{r^2}{\beta_c}\right\} \leq r\leq \max\left\{\beta_a,\frac{r^2}{\alpha_c}\right\}.
\end{equation*}
Since $r > 0$, the left inequality excludes $\beta_c<r<\alpha_a$, and the right inequality excludes $\beta_a<r<\alpha_c$.
\end{proof}

For the harmonic polynomials in Corollary~\ref{cor:harmonic}, the ratio $\frac{r b_{-1}(r)}{b_0(r)}=\frac{c_1}{a_0}r^2$ has infimum $0$ and supremum $\infty$ over $r>0$.
Thus Theorem~\ref{thm:annulus} gives the trivial bounds $\alpha=0$ and $\beta=\infty$.

\begin{figure}[t]
\centering
\includegraphics[width=.5\linewidth]{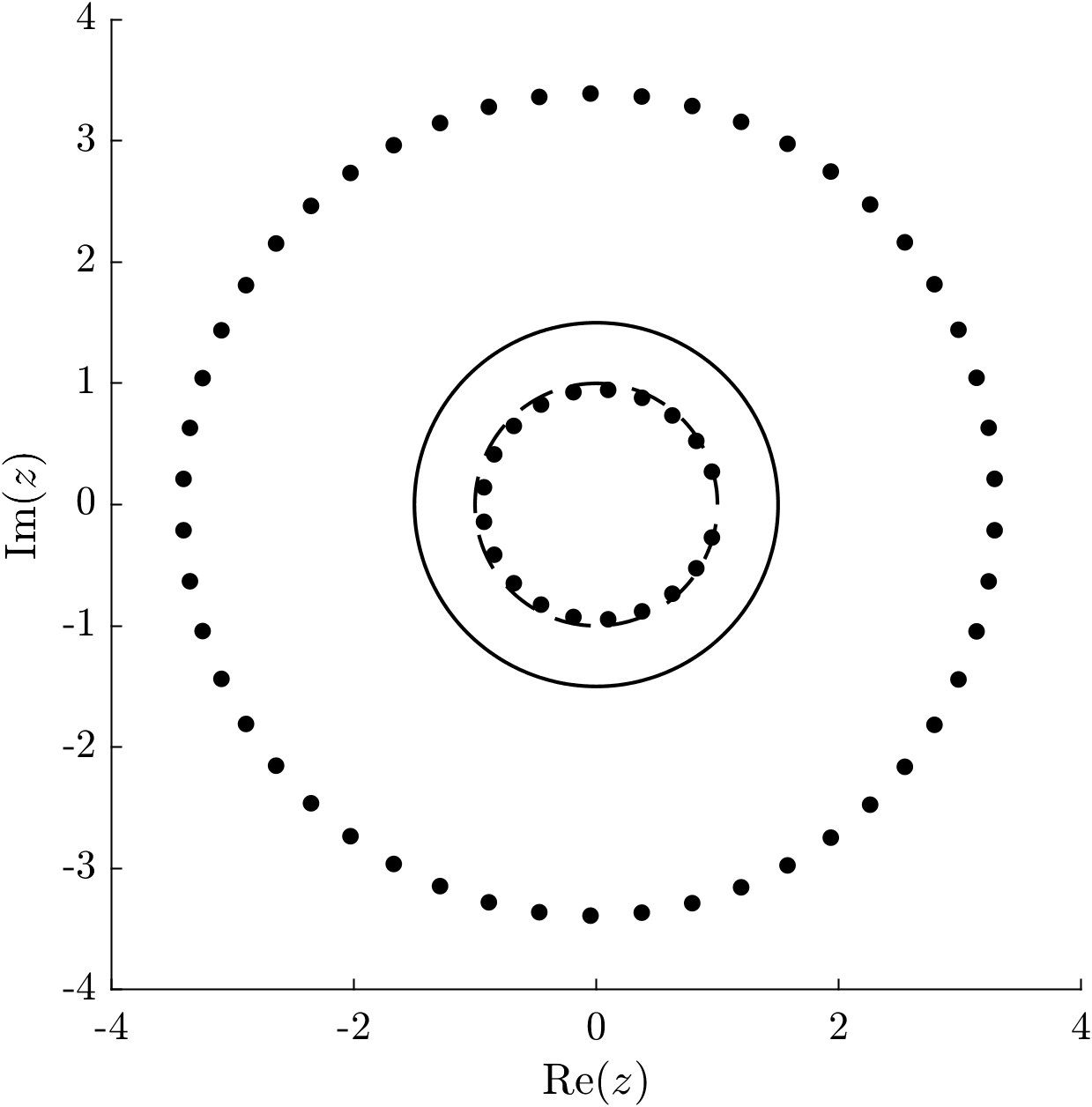}
\caption{Zeros of $f$ in Example~\ref{ex:harmonic_gap}. The dashed and solid
circles mark the inner and outer boundaries of the zero-free annulus.}
\label{fig:harmonic_gap}
\end{figure}

\begin{example} \label{ex:harmonic_gap}
Consider the harmonic polynomial
\begin{equation*}
f(z)=\sum_{k=0}^{30}\left(\frac{2z}{3}\right)^k+\sum_{k=1}^{20}\conj{z}^{k}.
\end{equation*}
The coefficient ratios in Corollary~\ref{cor:harmonic} give $\alpha_a=\beta_a=\frac32$ and $\alpha_c=\beta_c=1$. 
Thus the annulus $\{z \in \C: 1<\abs{z}<\frac32\}$ contains no zero of $f$.
Using the transport of images method~\cite{SeteZur2022}, we computed \emph{all} 70 zeros of $f$. 
Of these, 20 have $\abs{z}<1$ and 50 have $\abs{z}>\frac32$, as shown in Figure~\ref{fig:harmonic_gap}.
\end{example}

\paragraph{Acknowledgments and declaration of generative AI use.}
The author thanks Olivier Sète for several valuable comments that helped to improve the presentation of this work.

The author used OpenAI's GPT-6.2 Sol to help develop and check mathematical arguments, revise the exposition, and locate references. 
The final proofs were written and checked by the author. He takes full responsibility for the manuscript.
The author thanks Technische Universit\"at Berlin for providing access to its ChatGPT Edu pilot project. 

\small

\bibliography{enestroem_kakeya_polyanalytic}
\bibliographystyle{siam} 

\end{document}